\documentclass[12pt,leqno]{amsart}

\usepackage[a4paper,margin=25mm]{geometry}
\usepackage{amsmath,amssymb}
\usepackage{graphicx}
\usepackage{float}
\usepackage{xcolor}
\usepackage[hidelinks]{hyperref}
\newtheorem{theorem}{Theorem}

\newtheorem{lemma}[theorem]{Lemma}
\newtheorem{corollary}[theorem]{Corollary}

\title{Ordered Linear Dependence and Subset-Sum Rank}
\author{Dragomir Grozev}
\address{D. Grozev\\Institute of Mathematics and Informatics\\Bulgarian Academy
of Sciences\\Acad. G. Bonchev 8, 1113 Sofia, Bulgaria}
\email{drago.grozev@gmail.com}


\begin{document}


\begin{abstract}
Given a finite sequence of real numbers, we ask how small a set of real numbers can be if every term is a sum of distinct elements of that set. The smallest possible size is called the subset-sum rank. Following work of Moulton and Develin, we give lower bounds for this rank when the sequence grows rapidly.

We first prove that, among sufficiently many ordered vectors, some vector is a linear combination of preceding vectors, with an explicit bound on the coefficients. The proof gives an algorithm based on basis exchanges that increase the absolute determinant. We then use this result to bound subset-sum rank when the ratios between successive terms satisfy an average growth condition.

For powers of $2$, we recover the leading term of Moulton's announced entropy bound. For factorials, we improve Develin's leading coefficient from $1/2$ to $2/3$. For $N,N^2,\ldots,N^N$, we make the same improvement to Moulton's counting bound. We also obtain a positive correction of order $N/\ln N$ for this progression. We also apply the method to factorial powers, primorials, and the sequences $k^k$ and $r^{k^2}$.
\end{abstract}

\maketitle

\section{Introduction}

Given a finite set $P\subset\mathbb R$, its subset-sum rank is the smallest cardinality of a finite set $A\subset\mathbb R$ such that every element of $P$ is the sum of the elements of some subset of $A$. Following Moulton, we denote this quantity by $\operatorname{rk}(P)$. The representing numbers may be negative. For example, $\{-5,1,7,9\}$ represents $\{1,2,4,8,16\}$.

We study lower bounds for the subset-sum rank of rapidly increasing sequences. Our main growth condition concerns averages of consecutive ratios over subsets of indices. It allows some ratios to be small and does not require the ratios to be monotone. The numbers $x_1,\ldots,x_N$ may be chosen independently for each $N$; they need not belong to a fixed infinite sequence.

The systematic study of subset-sum representations was initiated by Moulton \cite{Moulton2001}, following a question of Gerry Myerson about consecutive powers of $2$. For $r>1$, put
\[
R_r(N)=\operatorname{rk}\{1,r,\ldots,r^{N-1}\}.
\]
For integers $r,N\ge2$, Moulton proved
\[
R_r(N)\ge
\frac{N}{\log_r((r-1)N)}.
\]
He also obtained upper bounds and used binary matrices and determinant estimates to establish independence criteria for rapidly growing sequences. Develin \cite{Develin2001} developed further linear-algebraic formulations and constructions. For factorials, his counting argument gives
\[
\operatorname{rk}\{1!,2!,\ldots,N!\}
\ge \left(\frac12-o(1)\right)N.
\]

Mills \cite{Mills2006} studied the relation between growth and subset-sum rank and proved that polynomially growing positive integer sequences have limiting rank zero. Lovitz and Steffan \cite[Theorem~3.1]{LovitzSteffan2022}  proved that if a sequence of nonzero complex numbers contains a subsequence $y_1,\ldots,y_p$, where $p\ge2$ and $|y_j|\ge2|y_{j-1}|$ for $2\le j\le p$, then every subset-sum representation has length at least $p/\log_2 p$.

Our first main result concerns ordered linear dependence. 

\begin{theorem}[Ordered linear dependence]
\label{thm:ordered_dependence}
Let $v_1,\ldots,v_N\in\mathbb R^d$ span $\mathbb R^d$, where $N>d\ge1$. Form the greedy basis by scanning the vectors in their given order and retaining each vector that is linearly independent of those already retained. Let $\delta$ be the absolute determinant of this basis, and let
\[
\Delta=
\max_{1\le i_1<\cdots<i_d\le N}
\left|\det(v_{i_1},\ldots,v_{i_d})\right|.
\]
Then there exist an index $k\in\{1,\ldots,N\}$, a set $I\subseteq\{1,\ldots,k-1\}$ with $|I|\le d$, and real coefficients $\alpha_i$, $i\in I$, such that
\[
v_k=\sum_{i\in I}\alpha_i v_i,
\qquad
|\alpha_i|\le
\left(\frac{\Delta}{\delta}\right)^{1/(N-d)}
\quad \forall i\in I.
\]
\end{theorem}

The proof is constructive. We start with the greedy basis and process the remaining vectors in their original order. If a coefficient exceeds the prescribed threshold in absolute value, we replace the corresponding basis vector by the current vector, increasing the absolute determinant. The procedure preserves the requirement that each unprocessed vector be represented using earlier basis vectors.

Determinant-increasing exchanges also occur in rank-revealing factorizations and barycentric-spanner constructions; see Gu and Eisenstat \cite{GuEisenstat1996}, Awerbuch and Kleinberg \cite{AwerbuchKleinberg2008}, and Goreinov et al.\ \cite{GoreinovEtAl2010}. The conclusion here combines the prescribed order with the determinant ratio $\Delta/\delta$ and the number $N-d$ of vectors outside a basis.

Applying this result to binary incidence vectors gives our second main theorem.

\begin{theorem}[Average-ratio bound]
\label{thm:average_ratio}
Fix constants $0<\eta<1$, $\alpha>0$, and $c>0$. For sufficiently large $N$, let
\[
0<x_1<x_2<\cdots<x_N
\]
be real numbers. Suppose that
\[
\frac{1}{|I|}
\sum_{k\in I}\frac{x_k}{x_{k-1}}
\ge cN^\alpha
\]
for every subset $I\subseteq\{2,\ldots,N\}$ satisfying $|I|\ge\eta N$.

Then every finite set $A\subset\mathbb R$ whose subset sums contain $x_1,\ldots,x_N$ satisfies
\[
|A|\ge
\frac{2(1-\eta)\alpha}{2\alpha+1}\,N
-
O_{\eta,\alpha,c}\!\left(\frac{N}{\ln N}\right).
\]
The threshold for $N$ and the implied constant depend only on $\eta,\alpha,c$.
\end{theorem}

The average condition guarantees that many consecutive ratios are large. Their endpoints form a subsequence to which the ordered determinant argument applies. 

If the hypothesis holds for every fixed $\eta>0$, with $c$ allowed to depend on $\eta$, we may let $\eta$ tend to zero after taking the asymptotic limit. This gives
\[
\operatorname{rk}\{x_1,\ldots,x_N\}
\ge
\left(\frac{2\alpha}{2\alpha+1}-o(1)\right)N.
\]
Thus, checking the average condition yields several applications.

\begin{corollary}[Factorials and related sequences]
\label{cor:applications}
Let $P_N$ be any one of the sets
\[
\{k!:1\le k\le N\},\qquad
\{k^k:1\le k\le N\},\qquad
\{p_k^\#:1\le k\le N\},
\]
where $p_k^\#=\prod_{j=1}^k p_j$ and $p_j$ is the $j$-th prime. Then
\[
\operatorname{rk}(P_N)
\ge \left(\frac23-o(1)\right)N.
\]
More generally, for every fixed $a>0$,
\[
\operatorname{rk}\{(k!)^a:1\le k\le N\}
\ge
\left(\frac{2a}{2a+1}-o(1)\right)N.
\]
For every fixed $r>1$,
\[
\operatorname{rk}\{r^{k^2}:1\le k\le N\}
=(1-o(1))N.
\]
\end{corollary}

For the first three examples, the consecutive ratios are at least $k$. For factorial powers they equal $k^a$. For quadratic exponents they grow exponentially with $k$, so the average condition holds for every fixed $\alpha>0$. These observations give short proofs of all the assertions. In particular, the factorial bound improves the leading coefficient in Develin's counting estimate from $1/2$ to $2/3$.

Fixed-ratio geometric progressions can also be treated by the average theorem, after selecting suitably spaced terms.

\begin{corollary}[Geometric progressions]
\label{cor:fixed-ratio}
For every fixed real number $r>1$,
\[
R_r(N)\ge
\left(2\ln r-o(1)\right)\frac{N}{\ln N}.
\]
\end{corollary}

For integer $r\ge2$, this doubles the leading coefficient in Moulton's original counting bound. The proof uses ordered linear dependence and the average-ratio condition.

The proof of the average theorem also retains an explicit determinant inequality. This permits sharper estimates when the average condition holds for subsets whose size decreases relative to $N$. In particular, let $D_d$ be the maximal absolute determinant of a binary $d\times d$ matrix. For $d=R_N(N)<N$, the ordered argument gives
\[
(N-1)^{N-d}<D_d.
\]
Together with
\[
D_d\le
\frac{(d+1)^{(d+1)/2}}{2^d},
\]
this yields the following refinement.

\begin{corollary}\label{cor:imo}
For every integer $N\ge2$,
\[
R_N(N)\ge\frac{2N}{3}.
\]
Moreover,
\[
R_N(N)\ge
\frac{2N}{3}
+
\left(\frac{2\ln6}{9}-o(1)\right)
\frac{N}{\ln N}
\qquad(N\to\infty).
\]
\end{corollary}

Subset-sum rank is unchanged by multiplication by a nonzero scalar, so the corollary also applies to $\{N,N^2,\ldots,N^N\}$. It strengthens the lower bound $N/2$ requested in IMO 2021 Problem 6, even when the representing numbers are allowed to be real.

Moulton \cite{Moulton2019} later announced the entropy-derived bound
\[
R_2(N)\ge \frac{2N}{\log_2(\pi eN/2)}.
\]
For powers of $2$, Corollary~\ref{cor:fixed-ratio} recovers the leading term of this bound by a constructive determinant argument. It also applies to every fixed real ratio $r>1$.

The ordered linear-dependence theorem and the average-ratio condition provide a common approach to these estimates and to sequences with irregular growth.

%%%%%%%%%%%%%%%%%%%%%%%%%%%%%%%%%%%%%%%%%%%%%%%%%%%%%%%%%5

\section{Proofs}

We first prove the ordered linear-dependence theorem. A determinant consequence of this theorem will then yield the average-ratio bound.

\begin{proof}[Proof of Theorem~\ref{thm:ordered_dependence}]
Put
\[
C=\left(\frac{\Delta}{\delta}\right)^{1/(N-d)}.
\]
Start with the greedy basis and process the remaining vectors in increasing order of their original indices.

Initially, every vector outside the greedy basis is a linear combination of earlier basis vectors. We preserve this property for all unprocessed vectors. Suppose that the current vector has representation
\[
v_k=\sum_{i\in B}a_i v_i,
\]
where $B$ is the current basis index set. By the stated property, $a_i=0$ whenever $i\ge k$. If every $|a_i|\le C$, the desired representation has been found.

Otherwise choose $j\in B$ with $|a_j|>C$ and replace $v_j$ by $v_k$. The resulting vectors form a basis, and
\[
v_j=\frac1{a_j}v_k
-\sum_{\substack{i\in B\\i\ne j}}\frac{a_i}{a_j}v_i.
\]
Every vector occurring with a nonzero coefficient on the right has index at most $k$. Substitution into the representations of the unprocessed vectors therefore preserves the requirement that their representing vectors have smaller indices.

The exchange multiplies the absolute determinant by $|a_j|>C$. If all $N-d$ steps require an exchange, the final absolute determinant exceeds
\[
\delta C^{N-d}=\Delta,
\]
a contradiction. Thus the procedure finds the required representation.
\end{proof}

We shall use
\begin{equation}\label{eq:binary-det-bounds}
D_d\le d^{d/2},
\qquad
D_d\le\frac{(d+1)^{(d+1)/2}}{2^d}.
\end{equation}
The first inequality follows directly from Hadamard's inequality. For the second, given a binary matrix $B$, apply Hadamard's inequality to
\[
\begin{pmatrix}
1 & \mathbf 1^{\mathsf T}\\
\mathbf 1 & J-2B
\end{pmatrix},
\]
where $\mathbf 1$ and $J$ have all entries equal to $1$. This matrix has entries in $\{-1,1\}$ and determinant of absolute value $2^d|\det B|$. Also, $D_a\le D_b$ for $a\le b$, by adjoining an identity block.

\begin{lemma}\label{lem:uniform-growth}
Let $0<y_1<\cdots<y_M$, and suppose that $y_k/y_{k-1}\ge r\ge2$ for $2\le k\le M$. If a set of $d<M$ real numbers represents these terms as subset sums, then
\[
(r-1)^{M-d}<D_d.
\]
\end{lemma}

\begin{proof}
Choose binary incidence vectors for the representations, and let $\rho\le d$ be the rank of their matrix. Retain $\rho$ independent rows. The resulting columns span $\mathbb R^\rho$, and any linear relation among them also holds among the original incidence vectors.

Their greedy basis has nonzero integer determinant, so its absolute determinant is at least $1$. The largest absolute basis determinant is at most $D_\rho$. Theorem~\ref{thm:ordered_dependence} therefore gives a relation
\[
y_k=\sum_{i<k}a_i y_i,
\qquad
|a_i|\le D_\rho^{1/(M-\rho)}.
\]
On the other hand,
\[
\sum_{i<k}y_i
\le y_k\sum_{j=1}^{k-1}r^{-j}
<\frac{y_k}{r-1}.
\]
Consequently,
\[
y_k
\le D_\rho^{1/(M-\rho)}\sum_{i<k}y_i
<
D_\rho^{1/(M-\rho)}\frac{y_k}{r-1},
\]
and hence
\[
(r-1)^{M-\rho}<D_\rho.
\]
Since $r-1\ge1$, $\rho\le d$, and $D_\rho\le D_d$, the conclusion follows.
\end{proof}

\begin{proof}[Proof of Theorem~\ref{thm:average_ratio}]
We first establish the determinant inequality that will also be used in the applications. Suppose that every selection of $h$ consecutive-term ratios has average at least $T\ge2$, where $1\le h\le N-1$. Here the selected indices need not be consecutive.

Arrange the ratios in increasing order:
\[
q_{(1)}\le\cdots\le q_{(N-1)},
\qquad q_k=\frac{x_k}{x_{k-1}}.
\]
Applying the hypothesis to the $h$ smallest ratios gives
\[
q_{(h)}
\ge\frac1h\sum_{j=1}^h q_{(j)}
\ge T.
\]
There are therefore at least $N-h$ ratios at least $T$. Choose their indices as
\[
k_1<\cdots<k_{N-h}.
\]
The subsequence
\[
x_{k_1-1},x_{k_1},x_{k_2},\ldots,x_{k_{N-h}}
\]
has $M=N-h+1$ terms, and every consecutive ratio in it is at least $T$. Indeed, for $j\ge2$,
\[
\frac{x_{k_j}}{x_{k_{j-1}}}
=
\frac{x_{k_j}}{x_{k_j-1}}
\frac{x_{k_j-1}}{x_{k_{j-1}}}
\ge T,
\]
because the original sequence is increasing.

Let $d=\operatorname{rk}\{x_1,\ldots,x_N\}$. If $d<M$, Lemma~\ref{lem:uniform-growth} yields
\begin{equation}\label{eq:average-determinant}
(T-1)^{M-d}<D_d,
\qquad M=N-h+1.
\end{equation}

Now take
\[
h=\lceil\eta N\rceil,
\qquad T=cN^\alpha.
\]
For sufficiently large $N$, we have $h\le N-1$, $T>2$, and
\[
M=(1-\eta)N+O(1).
\]
If $d\ge M$, the theorem is immediate. Otherwise, \eqref{eq:average-determinant} gives
\[
(M-d)\ln(T-1)
<
\frac d2\ln d
\le\frac d2\ln N.
\]
Thus
\[
d>
\frac{2M\ln(T-1)}
{\ln N+2\ln(T-1)}.
\]
Since $\ln(T-1)=\alpha\ln N+O_{\alpha,c}(1)$, we obtain
\[
d\ge
\frac{2\alpha}{2\alpha+1}M
-
O_{\alpha,c}\!\left(\frac{M}{\ln N}\right),
\]
which is the required estimate. All constants are independent of the chosen sequence.
\end{proof}

We now derive the applications by checking the average condition.

\begin{proof}[Proof of Corollary~\ref{cor:applications}]
First suppose that
\[
\frac{x_k}{x_{k-1}}\ge k^a
\qquad(2\le k\le N)
\]
for a fixed $a>0$. If $I$ has cardinality $\ell$, then
\[
\frac1{|I|}\sum_{k\in I}\frac{x_k}{x_{k-1}}
\ge
\frac1\ell\sum_{j=1}^{\ell}j^a
\ge
\frac{\ell^a}{a+1}.
\]
For $\ell\ge\eta N$, this is at least $\eta^a N^a/(a+1)$. The average-ratio theorem, followed by $\eta\downarrow0$, therefore gives
\[
\operatorname{rk}\{x_1,\ldots,x_N\}
\ge
\left(\frac{2a}{2a+1}-o(1)\right)N.
\]

For $(k!)^a$, the ratio is $k^a$. For $k^k$ and $p_k^\#$, respectively, the ratios satisfy
\[
\frac{k^k}{(k-1)^{k-1}}\ge k,
\qquad
\frac{p_k^\#}{p_{k-1}^\#}=p_k\ge k.
\]
This proves the factorial, factorial-power, and primorial assertions, as well as the assertion for $k^k$.

Finally, let $x_k=r^{k^2}$ with fixed $r>1$. For any $I$ of cardinality $\ell\ge\eta N$, its largest index is at least $\ell+1$. Hence
\[
\frac1{|I|}\sum_{k\in I}r^{2k-1}
\ge
\frac{r^{2\ell+1}}{\ell}
\ge
\frac{r^{2\eta N}}{N}.
\]
For every fixed $\alpha>0$, this exceeds $N^\alpha$ when $N$ is sufficiently large. The average-ratio theorem gives
\[
\liminf_{N\to\infty}
\frac{\operatorname{rk}\{r^{k^2}:1\le k\le N\}}{N}
\ge
\frac{2(1-\eta)\alpha}{2\alpha+1}.
\]
Letting $\eta\downarrow0$ and then $\alpha\to\infty$, and using the trivial upper bound $N$, proves the last assertion.
\end{proof}

\begin{proof}[Proof of Corollary~\ref{cor:fixed-ratio}]
Fix $r>1$, $a>0$, and $0<\eta<1$. Put
\[
t=\left\lceil\frac{a\ln N}{\ln r}\right\rceil,
\qquad
M=\left\lfloor\frac{N-1}{t}\right\rfloor+1.
\]
Select the progression
\[
1,r^t,r^{2t},\ldots,r^{(M-1)t}.
\]
Every consecutive ratio equals $r^t\ge N^a\ge M^a$, so the average condition holds with exponent $a$ and constant $1$.

Applying Theorem~\ref{thm:average_ratio} to these $M$ terms gives
\[
R_r(N)\ge
\frac{2(1-\eta)a}{2a+1}M
-
O_{\eta,a}\!\left(\frac{M}{\ln M}\right).
\]
Since
\[
M\sim\frac{N\ln r}{a\ln N},
\]
we obtain
\[
\liminf_{N\to\infty}
\frac{R_r(N)\ln N}{N}
\ge
\frac{2(1-\eta)\ln r}{2a+1}.
\]
Letting $\eta\downarrow 0$ and $a\downarrow 0$ proves the corollary.
\end{proof}

\begin{proof}[Proof of Corollary~\ref{cor:imo}]
Every ratio in $1,N,\ldots,N^{N-1}$ equals $N$, so the average condition holds even for singletons. Taking $h=1$ and $T=N$ in \eqref{eq:average-determinant} gives, for $d=R_N(N)<N$,
\[
(N-1)^{N-d}<D_d.
\]
If $d<2N/3$, then $N-d>d/2$ and $N-1\ge d$, so
\[
(N-1)^{N-d}
\ge d^{N-d}
\ge d^{d/2}
\ge D_d,
\]
a contradiction. Thus $d\ge2N/3$.

For the refinement, the sharper bound in \eqref{eq:binary-det-bounds} gives
\begin{equation}\label{eq:imo-log-determinant}
(N-d)\ln(N-1)
<
\frac{d+1}{2}\ln(d+1)-d\ln2.
\end{equation}
Fix $K>2\ln6/9$. If $d\ge2N/3+KN/\ln N$, the desired estimate already holds. Otherwise write
\[
d=\frac{2N}{3}+u\frac{N}{\ln N},
\qquad 0\le u<K.
\]
Expanding \eqref{eq:imo-log-determinant}, uniformly for bounded $u$, gives
\[
\frac N3\ln N-uN+o(N)
<
\frac N3\ln N+\frac u2N-\frac N3\ln6+o(N).
\]
Consequently,
\[
u\ge\frac{2\ln6}{9}-o(1),
\]
which proves the refined bound. The case $d=N$ is immediate.
\end{proof}

\end{document}